\documentclass[11pt]{article}
\usepackage[margin=1in]{geometry}
\usepackage{amsmath,amssymb,amsthm,mathtools}
\usepackage[T1]{fontenc}
\usepackage{lmodern}
\usepackage{microtype}
\usepackage[colorlinks=true,linkcolor=blue,citecolor=red,urlcolor=magenta]{hyperref}
\usepackage[colorlinks=true, linkcolor=blue, citecolor=red, urlcolor=magenta]{hyperref}
\newtheorem{theorem}{Theorem}[section]

\newtheorem{lemma}[theorem]{Lemma}
\newtheorem{corollary}[theorem]{Corollary}
\theoremstyle{definition}
\newtheorem{definition}[theorem]{Definition}
\theoremstyle{remark}
\newtheorem{remark}[theorem]{Remark}
\numberwithin{equation}{section}
\title{Continuous Functional Calculus for Frame-Valued Real Functions: Categorical and Rational-Interval Constructions}
\author{
Mostafa Abedi\thanks{Corresponding author.}\\
\small Esfarayen University of Technology\\
\small Esfarayen, North Khorasan, Iran\\
\small \texttt{ms-abedi@yahoo.com, abedi@esfarayen.ac.ir}
\and
Ali Akbar Estaji\thanks{Corresponding author.}\\
\small Faculty of Mathematics and Computer Science\\
\small Hakim Sabzevari University, Sabzevar, Iran\\
\small \texttt{aaestaji@hsu.ac.ir, aaestaji@gmail.com}
}
\date{}
\begin{document}
\maketitle

\begin{abstract}
Let $L$ be a frame, and let $\mathcal{R}L$ be the set of frame homomorphisms from $\mathcal{O}(\mathbb{R})$ to $L$. We study the pointfree continuous functional calculus associated with two elements of $\mathcal{R}L$. Given $\alpha,\beta\in\mathcal{R}L$ and a continuous map $F:\mathbb{R}^{2}\to\mathbb{R}$, we construct a frame homomorphism $F(\alpha,\beta):\mathcal{O}(\mathbb{R})\to L$. We give two proofs of this construction. The first is categorical and uses the universal property of the coproduct of frames. The second starts from an explicit formula on rational open intervals and verifies, in four steps, the relations needed to extend that assignment to a frame homomorphism. A corollary identifies the homomorphism obtained by the second method with $F(\alpha,\beta)$ from the first. We also record the finite-variable extension. No spatiality, separation, or complete-regularity assumption on $L$ is required.
\end{abstract}


\section{Introduction}

The pointfree approach to topology replaces spaces of points by frames of open sets and studies continuous maps through the corresponding frame homomorphisms. This perspective is useful when the objects under consideration need not have enough points to recover their structure by point evaluations. The general theory of frames and locales, including the frame of real numbers and its relation to real-valued functions, is developed in references such as \cite{BallWaltersWayland, Banaschewski1997, Johnstone,PicadoPultr}.

For a topological space $X$, the set $C(X)$ of all continuous
real-valued functions on $X$ forms a commutative ring with
identity under pointwise addition and multiplication. This ring
plays a fundamental role in the study of the interplay between
the algebraic properties of rings and the topological properties
of spaces. In particular, continuous real-valued functions can
be combined through the usual algebraic operations and, more
generally, through composition with continuous maps
$F:\mathbb{R}^{2}\to\mathbb{R}$. Indeed, if $f,g\in C(X)$, then
the function $x\mapsto F(f(x),g(x))$ is again continuous and
therefore belongs to $C(X)$. The systematic study of the
algebraic structure of $C(X)$ and its connections with the
topology of $X$ is a central theme in the theory of rings of
continuous functions; see Gillman and Jerison
\cite{GillmanJerison}.

The corresponding question in pointfree topology is to formulate
and establish an analogous result without making use of points
of the underlying space. For an arbitrary frame $L$, a
real-valued function is represented pointfreely by a frame
homomorphism from the frame $\mathcal{O}(\mathbb{R})$ of open
subsets of $\mathbb{R}$ into $L$. Thus, the analogue of the
closure of $C(X)$ under composition with continuous maps
requires showing that, for any two such frame homomorphisms
$\alpha,\beta:\mathcal{O}(\mathbb{R})\to L$ and any continuous
map $F:\mathbb{R}^{2}\to\mathbb{R}$, there exists a frame
homomorphism $\gamma:\mathcal{O}(\mathbb{R})\to L$ representing
the pointfree composition of $\alpha$ and $\beta$ with $F$.
Establishing this fact is the purpose of the present work.

The purpose of this paper is to establish the corresponding
continuous functional calculus for two such homomorphisms and
to present two complementary constructions. The first
construction is categorical: the two given homomorphisms
determine, by the universal property of the coproduct, a unique
frame homomorphism from $\mathcal{O}(\mathbb{R}^{2})$ into $L$.
Composing this homomorphism with the frame homomorphism induced
by $F:\mathbb{R}^{2}\to\mathbb{R}$ yields the desired element
of $\mathcal{R}L$. The second construction is based on rational
open intervals and rectangles. It gives an explicit formula
for the constructed homomorphism and describes how its values
are determined by the original two homomorphisms.

The two arguments have different emphases. The coproduct
construction explains the categorical origin of the result
and derives the formula on rational intervals from the
universal property. The second construction is independent
of the coproduct argument. Instead, it begins with the
proposed values on rational intervals and establishes, in
four steps, the relations needed to extend these values to
a frame homomorphism. These steps concern finite
intersections, interval unions, inner approximation, and
the top-element condition. A subsequent corollary identifies
the resulting homomorphism with the one obtained by
continuous functional calculus, showing that the two
constructions yield the same element of $\mathcal{R}L$.
Presenting both approaches allows the reader to compare the
categorical explanation of existence with a direct
construction based on rational intervals and covering
arguments.

For general background on frame (or locale) theory, we refer
the reader to \cite{Johnstone,PicadoPultr}. A \emph{frame}
(or \emph{locale}) is a complete lattice $L$ in which finite
meets distribute over arbitrary joins; that is, for every $a\in L$ and every family
$\{b_i\}_{i\in I}\subseteq L$,
\[
a\wedge\bigvee_{i\in I}b_i
=
\bigvee_{i\in I}(a\wedge b_i).
\]
A \emph{frame homomorphism} is a map between frames that
preserves arbitrary joins and finite meets, including the
empty join and the empty meet. Throughout the paper, $L$
denotes a frame, and we use $\wedge$ and $\vee$ for meet and
join, respectively. We write $1_L$ for the top element of
$L$ and omit subscripts whenever the frame is clear from
the context. For a topological space $X$, $\mathcal{O}(X)$
denotes the frame of open subsets of $X$.

\begin{definition}\cite{BallWaltersWayland,Banaschewski1997}
	For a frame $L$, let
	\[
	\mathcal{R}L
	=
	\left\{
	\alpha:\mathcal{O}(\mathbb{R})\longrightarrow L
	\;\middle|\;
	\alpha\text{ is a frame homomorphism}
	\right\}.
	\]
\end{definition}

\section{The coproduct construction}

We first give the categorical construction. Recall that the coproduct $A\oplus B$ of two frames is characterized by the universal property that any pair of frame homomorphisms from $A$ and $B$ into a frame $L$ extends uniquely to a frame homomorphism from $A\oplus B$ to $L$ (see \cite{Johnstone,PicadoPultr}).

\begin{lemma}\label{lem:coproduct}
Let $A$ and $B$ be frames, and let $A\oplus B$ be their coproduct in the category of frames. Denote the canonical injections by $\iota_A:A\to A\oplus B$ and $\iota_B:B\to A\oplus B$. For every frame $L$ and every pair of frame homomorphisms $\alpha:A\to L$ and $\beta:B\to L$, there is a unique frame homomorphism $h:A\oplus B\to L$ satisfying $h\circ\iota_A=\alpha$ and $h\circ\iota_B=\beta$. Moreover, the elements $\iota_A(a)\wedge\iota_B(b)$, with $a\in A$ and $b\in B$, generate $A\oplus B$ under arbitrary joins.
\end{lemma}

\begin{proof}
The existence and uniqueness of $h$ are precisely the universal property of the coproduct (see \cite{Johnstone,PicadoPultr}). For the generation assertion, observe that
\[
\iota_A(a)=\iota_A(a)\wedge\iota_B(1_B),\qquad
\iota_B(b)=\iota_A(1_A)\wedge\iota_B(b).
\]
The images of the two injections therefore belong to the join-generated subframe generated by the indicated elements. Since the coproduct is generated as a frame by the images of its canonical injections, and finite meets of the indicated generators again have the same form, every element of $A\oplus B$ is a join of such elements.
\end{proof}

\begin{lemma}\label{lem:real-coproduct}
	There is a canonical frame isomorphism
	\[
	\mathcal{O}(\mathbb{R}^{2})
	\cong
	\mathcal{O}(\mathbb{R})\oplus\mathcal{O}(\mathbb{R}).
	\]
	Under this isomorphism, the canonical injections are
	$U\mapsto U\times\mathbb{R}$ and
	$V\mapsto\mathbb{R}\times V$.
\end{lemma}

\begin{proof}
	Since $\mathbb{R}$ is locally compact, the frame of open
	subsets of $\mathbb{R}^{2}$ is the coproduct of two copies
	of the frame of open subsets of $\mathbb{R}$; see
	\cite[2.13, Chapter~II]{PicadoPultr}. Hence there is a
	canonical frame isomorphism
	\[
	\mathcal{O}(\mathbb{R}^{2})
	\cong
	\mathcal{O}(\mathbb{R})\oplus\mathcal{O}(\mathbb{R}).
	\]
	The canonical injections are the inverse-image frame
	homomorphisms induced by the two coordinate projections
	$\pi_1,\pi_2:\mathbb{R}^{2}\to\mathbb{R}$.
	Consequently, they are given by
	\[
	U\longmapsto U\times\mathbb{R},
	\qquad
	V\longmapsto\mathbb{R}\times V,
	\]
	respectively.
\end{proof}

We now establish the continuous functional calculus for two
elements of $\mathcal{R}L$ by using the coproduct property
of frames. The key observation is that the two frame
homomorphisms $\alpha,\beta:\mathcal{O}(\mathbb{R})\to L$
induce a unique frame homomorphism
from $\mathcal{O}(\mathbb{R}^{2})$ to $L$, under the
canonical coproduct isomorphism of
Lemma~\ref{lem:real-coproduct}. Composing this homomorphism
with the frame homomorphism induced by a continuous map
$F:\mathbb{R}^{2}\to\mathbb{R}$ gives the desired
real-valued element of $\mathcal{R}L$.
\begin{theorem}\label{thm:coproduct}
Let $\alpha,\beta\in\mathcal{R}L$ and let $F:\mathbb{R}^{2}\to\mathbb{R}$ be continuous. Then the composite construction described below defines an element $F(\alpha,\beta)\in\mathcal{R}L$.
\end{theorem}

\begin{proof}
We divide the construction into four steps.

\medskip\noindent\textbf{Step 1. Constructing a homomorphism on $\mathcal{O}(\mathbb{R}^{2})$.}
By Lemmas~\ref{lem:coproduct} and~\ref{lem:real-coproduct}, the frame homomorphisms $\alpha,\beta:\mathcal{O}(\mathbb{R})\to L$ induce a unique frame homomorphism
\[
h_{\alpha,\beta}:\mathcal{O}(\mathbb{R}^{2})\longrightarrow L
\]
such that, for all open $U,V\subseteq\mathbb{R}$,
\[
h_{\alpha,\beta}(U\times\mathbb{R})=\alpha(U),\qquad
h_{\alpha,\beta}(\mathbb{R}\times V)=\beta(V).
\]

\medskip\noindent\textbf{Step 2. Formula on rectangles.}
Since $U\times V=(U\times\mathbb{R})\cap(\mathbb{R}\times V)$ and $h_{\alpha,\beta}$ preserves finite meets,
\[
h_{\alpha,\beta}(U\times V)=\alpha(U)\wedge\beta(V).
\]
Every open subset $W$ of $\mathbb{R}^{2}$ is the union of all open rectangles contained in it. Preservation of arbitrary joins therefore gives
\begin{equation}\label{eq:rectangle-formula}
h_{\alpha,\beta}(W)=\bigvee_{\substack{U,V\in\mathcal{O}(\mathbb{R})\\U\times V\subseteq W}}
\alpha(U)\wedge\beta(V).
\end{equation}

\medskip\noindent\textbf{Step 3. The inverse-image homomorphism induced by $F$.}
Continuity of $F$ implies that
\[
F^{-1}:\mathcal{O}(\mathbb{R})\longrightarrow\mathcal{O}(\mathbb{R}^{2}),\qquad
W\longmapsto F^{-1}(W),
\]
is a frame homomorphism. Indeed, inverse images preserve arbitrary unions, finite intersections, the empty set, and the whole space.

\medskip\noindent\textbf{Step 4. Definition and conclusion.}
Define
\[
F(\alpha,\beta)=h_{\alpha,\beta}\circ F^{-1}.
\]
This is a composite of frame homomorphisms and hence belongs to $\mathcal{R}L$. Combining this definition with \eqref{eq:rectangle-formula}, we obtain, for every open $W\subseteq\mathbb{R}$,
\begin{equation}\label{eq:explicit-functional-calculus}
F(\alpha,\beta)(W)=\bigvee_{\substack{U,V\in\mathcal{O}(\mathbb{R})\\U\times V\subseteq F^{-1}(W)}}
\alpha(U)\wedge\beta(V).
\end{equation}
The uniqueness of $h_{\alpha,\beta}$ follows from the coproduct property, so the construction is canonical.
\end{proof}

\begin{remark}
The proof uses only that $\alpha$ and $\beta$ are frame homomorphisms and that $F$ is continuous. No spatiality, complete regularity, or separation assumption on $L$ is needed.
\end{remark}

\section{A direct rational-interval construction}

We now give a second proof of the binary continuous functional calculus. Unlike the preceding proof, this argument starts with the proposed values on rational open intervals and verifies directly that they satisfy the relations needed to extend to a frame homomorphism. In particular, we do not use the coproduct property in this construction.

For $p,q\in\mathbb{Q}$ with $p<q$, write $(p,q)$ for the corresponding rational open interval. For any $\alpha\in\mathcal{R}L$, we abbreviate $\alpha((p,q))$ to $\alpha(p,q)$. 

The following elementary refinement fact will be used in the four steps of the proof. It is the point at which the continuity of $F$ enters the interval argument.
We first recall two facts about the real line and
compact metric spaces that will be used in the proof of the
next lemma. For details, we refer the reader to
\cite[Theorem~29.2]{Munkres} and
\cite[Lemma~27.5]{Munkres},
respectively.
\begin{lemma}\label{lem:compact-intervals}
	Let $U$ be a nonempty open interval in $\mathbb{R}$.
	Then there exist closed intervals $K_U$ and $K_U^+$,
	with rational endpoints, such that
	\[
	K_U\subseteq\operatorname{int}(K_U^+)
	\subseteq K_U^+\subseteq U.
	\]
	In particular, both $K_U$ and $K_U^+$ are compact.
\end{lemma}

\begin{lemma}[Lebesgue number lemma]
	\label{lem:lebesgue-number}
	Let $(X,d)$ be a compact metric space, and let
	$\mathcal{U}$ be an open cover of $X$. Then there exists
	$\delta>0$ such that every nonempty subset $E\subseteq X$
	with
	\[
	\operatorname{diam}(E)<\delta
	\]
	is contained in some member of $\mathcal{U}$.
\end{lemma}

\begin{lemma}
	\label{lem:rectangular-refinement}
	Let	$\alpha,\beta:\mathcal{O}(\mathbb{R})\to L$ be frame
	homomorphisms and let $U,V$ be bounded open intervals.
	Suppose that a family of open rectangles $\{A_\lambda\times B_\lambda:\lambda\in\Lambda\}$ covers $U\times V$. Then
	\[
	\alpha(U)\wedge\beta(V)
	\leq
	\bigvee_{\lambda\in\Lambda}
	\bigl(\alpha(A_\lambda)\wedge\beta(B_\lambda)\bigr).
	\]
\end{lemma}

\begin{proof}
	By Lemma~\ref{lem:compact-intervals}, we can choose compact
	intervals $K_U,K_U^+$ and $K_V,K_V^+$ such that
	\[
	K_U\subseteq\operatorname{int}(K_U^+)
	\subseteq K_U^+\subseteq U,
\qquad\text{and} \qquad
	K_V\subseteq\operatorname{int}(K_V^+)
	\subseteq K_V^+\subseteq V.
	\]
	In particular, the intervals $K_U^+$ and $K_V^+$ are
	compact. Since $K_U^+\subseteq U$ and $K_V^+\subseteq V$, we have
	\[
	K_U^+\times K_V^+\subseteq U\times V.
	\]
	By hypothesis, the family
	$\{A_\lambda\times B_\lambda:\lambda\in\Lambda\}$
	covers $U\times V$. Consequently, it also covers
	$K_U^+\times K_V^+$.
	The rectangle $K_U^+\times K_V^+$ is compact, by the
	Heine--Borel theorem applied in $\mathbb{R}^2$.
	Therefore, there are finitely many indices
	$\lambda_1,\ldots,\lambda_m\in\Lambda$ such that
	\[
	K_U^+\times K_V^+
	\subseteq
	\bigcup_{t=1}^{m}
	(A_{\lambda_t}\times B_{\lambda_t}).
	\]
	Thus
	$
	\mathcal{U}
	=
	\{A_{\lambda_t}\times B_{\lambda_t}:1\leq t\leq m\}
	$
	is a finite open cover of the compact metric space
	$K_U^+\times K_V^+$, equipped with the Euclidean metric.
		By the Lebesgue number lemma
	(Lemma~\ref{lem:lebesgue-number}), there exists
	$\delta>0$ such that every nonempty subset of
	$K_U^+\times K_V^+$ having diameter less than $\delta$
	is contained in one of the rectangles
	$A_{\lambda_t}\times B_{\lambda_t}$.
	
	We now construct finite families of open intervals
	$C_1,\ldots,C_k$ and $D_1,\ldots,D_\ell$ such that
	\[
	K_U\subseteq\bigcup_{i=1}^{k}C_i,
	\qquad
	K_V\subseteq\bigcup_{j=1}^{\ell}D_j,
	\]
	and
	\[
	C_i\subseteq\operatorname{int}(K_U^+),
	\qquad
	D_j\subseteq\operatorname{int}(K_V^+),
	\]
	with
	\[
	\operatorname{diam}(C_i)<\frac{\delta}{2},
	\qquad
	\operatorname{diam}(D_j)<\frac{\delta}{2}.
	\]
	
	To see that such families exist, for each $x\in K_U$
	choose an open interval $C_x$ containing $x$ such that
	\[
	C_x\subseteq\operatorname{int}(K_U^+),
	\qquad
	\operatorname{diam}(C_x)<\frac{\delta}{2}.
	\]
	The family $\{C_x:x\in K_U\}$ covers $K_U$.
	Since $K_U$ is compact, a finite subfamily covers $K_U$.
	This gives $C_1,\ldots,C_k$. The same argument, applied
	to $K_V$, gives $D_1,\ldots,D_\ell$.
		For every $i$ and $j$, the rectangle $C_i\times D_j$
	is contained in $K_U^+\times K_V^+$. Moreover, with
	respect to the Euclidean metric,
	\[
		\operatorname{diam}(C_i\times D_j)
		\leq
		\sqrt{
			\operatorname{diam}(C_i)^2+
			\operatorname{diam}(D_j)^2
		}
		<
		\sqrt{\frac{\delta^2}{4}+\frac{\delta^2}{4}}
		<\delta.
	\]
	It follows from the choice of $\delta$ that each rectangle
	$C_i\times D_j$ is contained in one of the selected
	rectangles $A_{\lambda_t}\times B_{\lambda_t}$.
	Consequently, for every pair $(i,j)$ there is an index
	$t=t(i,j)$ such that
	\[
	C_i\subseteq A_{\lambda_t},
	\qquad
	D_j\subseteq B_{\lambda_t}.
	\]	
	Since the intervals $C_1,\ldots,C_k$ cover $K_U=[a,b]$,
	they also cover $(a,b)$. Similarly, the intervals
	$D_1,\ldots,D_\ell$ cover $(c,d)$, where
	$K_V=[c,d]$. By monotonicity and preservation of finite
	joins by the frame homomorphisms, we obtain
	\[
	\alpha((a,b))
	\leq
	\bigvee_{i=1}^{k}\alpha(C_i),
	\qquad
	\beta((c,d))
	\leq
	\bigvee_{j=1}^{\ell}\beta(D_j).
	\]
	Therefore, using distributivity in the frame $L$,
	\[
	\begin{aligned}
		&\alpha((a,b))\wedge\beta((c,d))\\
		&\quad\leq
		\left(\bigvee_{i=1}^{k}\alpha(C_i)\right)
		\wedge
		\left(\bigvee_{j=1}^{\ell}\beta(D_j)\right)\\
		&\quad=
		\bigvee_{i=1}^{k}\bigvee_{j=1}^{\ell}
		\bigl(\alpha(C_i)\wedge\beta(D_j)\bigr)\\
		&\quad\leq
		\bigvee_{t=1}^{m}
		\bigl(\alpha(A_{\lambda_t})
		\wedge\beta(B_{\lambda_t})\bigr)\\
		&\quad\leq
		\bigvee_{\lambda\in\Lambda}
		\bigl(\alpha(A_\lambda)\wedge\beta(B_\lambda)\bigr).
	\end{aligned}
	\]
	
	Finally, the rational open intervals $(a,b)$ satisfying
	$[a,b]\subseteq U$ form a basis for $U$. Hence, since
	$\alpha$ preserves arbitrary joins,
	\[
	\alpha(U)
	=
	\bigvee_{\substack{a,b\in\mathbb{Q}\\
			a<b,\ [a,b]\subseteq U}}
	\alpha((a,b)).
	\]
	Similarly,
	\[
	\beta(V)
	=
	\bigvee_{\substack{c,d\in\mathbb{Q}\\
			c<d,\ [c,d]\subseteq V}}
	\beta((c,d)).
	\]
	Distributing the meet over these joins, we conclude that
	\[
	\begin{aligned}
		\alpha(U)\wedge\beta(V)
		&=
		\bigvee_{\substack{[a,b]\subseteq U\\
				[c,d]\subseteq V}}
		\bigl(\alpha((a,b))\wedge\beta((c,d))\bigr)\\
		&\leq
		\bigvee_{\lambda\in\Lambda}
		\bigl(\alpha(A_\lambda)\wedge\beta(B_\lambda)\bigr).
	\end{aligned}
	\]
	This proves the required inequality.
\end{proof}

\begin{theorem}\label{thm:rational}
	Let $\alpha,\beta\in\mathcal{R}L$ and let
	$F:\mathbb{R}^{2}\to\mathbb{R}$ be continuous. For rational $p<q$, define
\begin{equation}\label{eq:g-definition}
g(p,q)=\bigvee\left\{
\alpha(p_1,q_1)\wedge\beta(p_2,q_2):
\begin{array}{l}
p_1,q_1,p_2,q_2\in\mathbb{Q},\quad p_1<q_1,\ p_2<q_2,\\
(p_1,q_1)\times(p_2,q_2)\subseteq F^{-1}((p,q))
\end{array}
\right\}.
\end{equation}
Then there is a unique frame homomorphism
$$ \gamma:\mathcal{O}(\mathbb{R})\longrightarrow L$$ such that $\gamma((p,q))=g(p,q)$ for all rational $p<q$.
\end{theorem}

\begin{proof}
We verify directly the interval relations that yield the required frame homomorphism. For convenience, if $I=(p,q)$ is a rational open interval, we write $g(I)=g(p,q)$ and put $g(\varnothing)=0$. If $I\subseteq J$, the definition immediately gives $g(I)\leq g(J)$.

\medskip\noindent\textbf{Step 1. Preservation of finite intersections.}
Let $I=(p,q)$ and $J=(r,s)$ be rational open intervals. By frame distributivity,
\[
\begin{aligned}
g(I)\wedge g(J)
=\bigvee_{\substack{U\times V\subseteq F^{-1}(I)\\
                     U'\times V'\subseteq F^{-1}(J)}}
\bigl(\alpha(U)\wedge\beta(V)\wedge
      \alpha(U')\wedge\beta(V')\bigr),
\end{aligned}
\]
where all four intervals are rational and nonempty. Since $\alpha$ and $\beta$ preserve finite meets, each term in this join is
$\alpha(U\cap U')\wedge\beta(V\cap V')$. If either intersection is empty, this term is $0$. Otherwise,
\[
(U\cap U')\times(V\cap V')
\subseteq F^{-1}(I\cap J),
\]
so the term is below $g(I\cap J)$. This proves $g(I)\wedge g(J)\leq g(I\cap J)$. Conversely, every rational rectangle contained in $F^{-1}(I\cap J)$ is contained in both $F^{-1}(I)$ and $F^{-1}(J)$. Its corresponding term therefore occurs in both $g(I)$ and $g(J)$. Hence
$ g(I\cap J)\leq g(I)\wedge g(J)$. We conclude that
\[
g(I)\wedge g(J)=g(I\cap J).
\tag{1}
\]

\medskip\noindent\textbf{Step 2. Compatibility with the union of overlapping intervals.}
Let $p,r,q,s\in\mathbb{Q}$ satisfy
\[
p\leq r<q\leq s.
\]
Then $(p,s)=(p,q)\cup(r,s)$. Monotonicity gives $g(p,q)\vee g(r,s)\leq g(p,s)$. For the reverse inequality, take any rational rectangle $U\times V$ occurring in the definition of $g(p,s)$. Thus
\[
U\times V\subseteq F^{-1}((p,s)).
\]
The two open sets $F^{-1}((p,q))$ and $F^{-1}((r,s))$ cover $F^{-1}((p,s))$, and hence their intersections with $U\times V$ cover $U\times V$. Because rational open rectangles form a basis of $\mathbb{R}^{2}$, the family of all rational rectangles contained in one of
\[
(U\times V)\cap F^{-1}((p,q)),
\qquad
(U\times V)\cap F^{-1}((r,s))
\]
is an open-rectangle cover of $U\times V$. Applying Lemma~\ref{lem:rectangular-refinement}, we obtain
\[
\alpha(U)\wedge\beta(V)
\leq g(p,q)\vee g(r,s).
\]
Taking the join over all rectangles in the definition of $g(p,s)$ yields
\[g(p,s)=g(p,q)\vee g(r,s).
\tag{2}
\]

\medskip\noindent\textbf{Step 3. Approximation from within.}
Fix rational $p<q$. If $p<r<s<q$, then $(r,s)\subseteq(p,q)$, so monotonicity gives
\[
\bigvee_{\substack{r,s\in\mathbb{Q}\\p<r<s<q}}g(r,s)
\leq g(p,q).
\]
For the reverse inequality, consider a rational rectangle $U\times V$ occurring in the definition of $g(p,q)$. Thus
$ U\times V\subseteq F^{-1}((p,q))$. For each point $z\in U\times V$, continuity of $F$ and density of $\mathbb{Q}$ allow us to choose rational numbers $r_z,s_z$ such that
\[
p<r_z<F(z)<s_z<q.
\]
The open sets $F^{-1}((r,s))$, with rational $p<r<s<q$, therefore cover $U\times V$. Refining this cover by rational open rectangles and applying Lemma~\ref{lem:rectangular-refinement}, we get
\[
\alpha(U)\wedge\beta(V)
\leq
\bigvee_{\substack{r,s\in\mathbb{Q}\\p<r<s<q}}g(r,s).
\]
Taking the join over all rectangles in the definition of $g(p,q)$ gives
\[
g(p,q)=\bigvee_{\substack{r,s\in\mathbb{Q}\\p<r<s<q}}g(r,s).
\tag{3}
\]

\medskip\noindent\textbf{Step 4. The top element.}
Since $\alpha$ and $\beta$ are frame homomorphisms and the rational open intervals cover $\mathbb{R}$,
\[
\bigvee_{p_1<q_1\in\mathbb{Q}}\alpha(p_1,q_1)=1_L,
\qquad
\bigvee_{p_2<q_2\in\mathbb{Q}}\beta(p_2,q_2)=1_L.
\]
Consequently,
\[
1_L=
\bigvee_{\substack{p_1<q_1\\p_2<q_2}}
\bigl(\alpha(p_1,q_1)\wedge\beta(p_2,q_2)\bigr).
\tag{4}
\]
Fix one rectangle $U\times V$ occurring in this join. The family $\{F^{-1}((p,q)):p,q\in\mathbb{Q},\ p<q\}$ 
covers $\mathbb{R}^{2}$, and hence covers $U\times V$. Refining this cover by rational open rectangles and applying Lemma~\ref{lem:rectangular-refinement}, we obtain
\[
\alpha(U)\wedge\beta(V)
\leq\bigvee_{p<q\in\mathbb{Q}}g(p,q).
\]
Taking the join over all the rectangles in (4), we conclude that
\[
\bigvee_{p<q\in\mathbb{Q}}g(p,q)=1_L.
\tag{5}
\]

\medskip
We now explain why these four properties give a frame homomorphism. Relations (1) and (3) imply that $g$ is monotone and is stable under passage to rational intervals whose closures lie inside a given interval. Together with (2), they imply the basis-cover relation: whenever a rational interval $I$ is covered by a family of rational open intervals $\{I_\lambda\}_{\lambda\in\Lambda}$, one has
\[
g(I)\leq\bigvee_{\lambda\in\Lambda}g(I_\lambda).
\tag{6}
\]
Indeed, by (3) it is enough to prove this for a rational interval $J$ with $\overline J\subseteq I$. Compactness of $\overline J$ gives a finite subcover from the family $\{I_\lambda\}$. The union of these finitely many intervals has a connected component $K$ containing $\overline J$. Since the intervals are open intervals, this component is itself an interval, and it is the union of a finite subfamily whose intersection graph is connected. We may therefore order that subfamily so that each interval after the first meets the union of its predecessors. Repeated application of (2), with monotonicity when one interval is contained in another, shows that $g(K)$ is the join of the $g(I_\lambda)$ over this subfamily. Since $J\subseteq K$, monotonicity gives $g(J)\leq g(K)\leq\bigvee_{\lambda\in\Lambda}g(I_\lambda)$. This proves (6).

For an arbitrary open set $W\subseteq\mathbb{R}$, define
\[
\gamma(W)=\bigvee\{g(p,q):p,q\in\mathbb{Q},\ p<q,\ (p,q)\subseteq W\}.
\tag{7}
\]
The definition and monotonicity show that $\gamma((p,q))=g(p,q)$ for every rational interval. We next check arbitrary joins. Let $\{W_t:t\in T\}$ be a family of open subsets of $\mathbb{R}$. Monotonicity gives
\[
\bigvee_{t\in T}\gamma(W_t)\leq\gamma\left(\bigcup_{t\in T}W_t\right).
\]
Conversely, let $I$ be a rational open interval contained in $\bigcup_{t\in T}W_t$. The rational intervals $J$ that are contained in some $W_t$ and in $I$ form a rational-interval cover of $I$. By (6),
\[
g(I)\leq\bigvee_{\substack{J\subseteq I\\J\subseteq W_t\text{ for some }t}}g(J)
\leq\bigvee_{t\in T}\gamma(W_t).
\]
Taking the join over all such $I$ yields
\[
\gamma\left(\bigcup_{t\in T}W_t\right)
\leq\bigvee_{t\in T}\gamma(W_t).
\]
Thus $\gamma$ preserves arbitrary joins.

Moreover, using (1) and the fact that rational intervals form a basis, we have
\[
\begin{aligned}
\gamma(W)\wedge\gamma(Z)
&=\bigvee_{\substack{I\subseteq W,\,J\subseteq Z\\I,J\text{ rational intervals}}}
   \bigl(g(I)\wedge g(J)\bigr)\\
&=\bigvee_{\substack{I\subseteq W,\,J\subseteq Z}}
   g(I\cap J)
 =\gamma(W\cap Z).
\end{aligned}
\]
Finally, (5) gives $\gamma(\mathbb{R})=1_L$, and (7) gives $\gamma(\varnothing)=0_L$. Thus $\gamma$ is a frame homomorphism. Since every open subset of $\mathbb{R}$ is a union of rational open intervals, formula (7) also proves uniqueness.
\end{proof}

\begin{corollary}
\label{cor:rational-identification}
Under the hypotheses of Theorem~\ref{thm:rational}, the frame homomorphism $\gamma$ constructed there is exactly the element $F(\alpha,\beta)$ obtained in Theorem~\ref{thm:coproduct}. In particular, for every rational $p<q$,
\[
\gamma((p,q))=F(\alpha,\beta)((p,q))
=\bigvee_{\substack{p_1<q_1,\ p_2<q_2\in\mathbb{Q}\\
(p_1,q_1)\times(p_2,q_2)\subseteq F^{-1}((p,q))}}
\alpha(p_1,q_1)\wedge\beta(p_2,q_2).
\]
\end{corollary}

\begin{proof}
By the explicit formula in Theorem~\ref{thm:coproduct},
\[
F(\alpha,\beta)((p,q))=
\bigvee_{\substack{U,V\in\mathcal{O}(\mathbb{R})\\
U\times V\subseteq F^{-1}((p,q))}}
\alpha(U)\wedge\beta(V).
\]
Since rational open intervals form a basis, every open set $U\subseteq\mathbb{R}$ is the union of the rational open intervals contained in it. Thus
\[
\alpha(U)=\bigvee_{(p_1,q_1)\subseteq U}\alpha(p_1,q_1),
\qquad
\beta(V)=\bigvee_{(p_2,q_2)\subseteq V}\beta(p_2,q_2),
\]
where the endpoints are rational. Distributing the meet over these joins shows that the preceding formula is unchanged if the join is restricted to rational rectangles. Consequently,
\[
F(\alpha,\beta)((p,q))=g(p,q)=\gamma((p,q)).
\]
Since rational open intervals generate $\mathcal{O}(\mathbb{R})$ under arbitrary joins, two frame homomorphisms agreeing on all rational open intervals agree on every open subset of $\mathbb{R}$. Hence $\gamma=F(\alpha,\beta)$.
\end{proof}

The two constructions yield the same element of $\mathcal{R}L$,
as established in Corollary~\ref{cor:rational-identification}.
The coproduct construction emphasizes the universal property
underlying the functional calculus, whereas the rational-interval
construction provides an explicit description in terms of
rational rectangles. Thus, the two approaches offer complementary
perspectives: one is categorical, while the other makes the
interval and covering arguments explicit.

The same idea extends naturally to any finite number of
variables.

\begin{corollary}\label{cor:finite}
	Let $n\geq 1$, let $\alpha_1,\ldots,\alpha_n\in\mathcal{R}L$,
	and let $F:\mathbb{R}^{n}\to\mathbb{R}$ be continuous.
	Then the composite construction
	\[
	F(\alpha_1,\ldots,\alpha_n):
	\mathcal{O}(\mathbb{R})\longrightarrow L
	\]
	defines an element of $\mathcal{R}L$.
\end{corollary}

\begin{proof}
	The frame $\mathcal{O}(\mathbb{R}^{n})$ is the coproduct of
	$n$ copies of $\mathcal{O}(\mathbb{R})$. Hence
	$\alpha_1,\ldots,\alpha_n$ induce a unique frame homomorphism
	\[
	h_{\alpha_1,\ldots,\alpha_n}:
	\mathcal{O}(\mathbb{R}^{n})\longrightarrow L.
	\]
	The continuous map $F$ induces the frame homomorphism
	\[
	F^{-1}:\mathcal{O}(\mathbb{R})
	\longrightarrow\mathcal{O}(\mathbb{R}^{n}).
	\]
	Their composite is a frame homomorphism from
	$\mathcal{O}(\mathbb{R})$ to $L$, as required.
\end{proof}

\section*{Concluding remarks}
The two constructions of the continuous functional calculus
provide complementary perspectives on the same result. The
coproduct construction establishes the existence of the
functional calculus through the universal property of the
coproduct and derives the rectangle formula as a consequence.
In contrast, the rational-interval construction gives a
direct and explicit description of the resulting frame
homomorphism by verifying the required relations for its
values on rational open intervals. The identification
established in Corollary~\ref{cor:rational-identification}
shows that both constructions yield the same element of
$\mathcal{R}L$.

Thus, the coproduct approach highlights the categorical
structure underlying the construction, whereas the
rational-interval approach makes the interval and covering
arguments explicit. In particular, the latter provides a
concrete formula that can be useful for explicit calculations.
The results also show that the continuous functional calculus
is available for every frame $L$, without requiring
spatiality, complete regularity, or any additional separation
assumptions. Finally, the finite-variable extension shows
that the same construction applies to continuous maps
$F:\mathbb{R}^{n}\to\mathbb{R}$ for every finite $n\geq 1$.

\section*{Declaration of AI}

AI was used for language and grammar editing to enhance the manuscript's clarity and style. The authors created all mathematical content, results, proofs, and interpretations. The authors reviewed and verified all AI-assisted output and take full responsibility for the article's content.

\end{document}